\documentclass[11pt]{amsart}
\usepackage[english]{babel}
\usepackage[letterpaper,margin=1.13in]{geometry}
\usepackage{amsmath,amssymb,amsthm,aliascnt}
\usepackage[colorlinks=true,allcolors=blue]{hyperref}
\numberwithin{equation}{section}
\newtheorem{theorem}{Theorem}[section]
\newaliascnt{lemma}{theorem}
\newtheorem{lemma}[lemma]{Lemma}\aliascntresetthe{lemma}
\newaliascnt{proposition}{theorem}
\newtheorem{proposition}[proposition]{Proposition}\aliascntresetthe{proposition}
\newaliascnt{corollary}{theorem}
\newtheorem{corollary}[corollary]{Corollary}\aliascntresetthe{corollary}
\theoremstyle{remark}
\newaliascnt{remark}{theorem}
\newtheorem{remark}[remark]{Remark}\aliascntresetthe{remark}

\newcommand{\R}{\mathbb R}\newcommand{\T}{\mathbb T}\newcommand{\Z}{\mathbb Z}

\newcommand{\tr}{\operatorname{tr}}
\newcommand{\Cb}[1]{C_b^{#1}}
\newcommand{\leanrepo}{https://github.com/wybwyb1/Global-wellposedness-for-nonlinear-dispersive-equation-with-non-decaying-initial-data}
\newcommand{\leancommit}{e468dfd06f71522f28af30c34b26a2c2e55977ea}
\title[KdV with non-decaying initial data]{Global well-posedness of the Korteweg--de Vries equation with smooth non-decaying initial data}
\author{Yubo Wang}
\address{Sino-Danish College, University of Chinese Academy of Sciences, Beijing 100049, China}
\email{wangyubo22@mails.ucas.ac.cn}
\begin{document}
\begin{abstract}
We establish global well-posedness of the Korteweg--de Vries equation on the real line for arbitrary real smooth initial data with all spatial derivatives bounded. No spatial decay, periodicity, or arithmetic assumption is required. The flow is continuous in the Fr\'echet topology of bounded smooth functions and is also continuous in the local smooth topology on bounded sets. For each nonnegative integer $m$ and each $\varepsilon>0$, the $m$th spatial derivative grows at most like $(1+|t|)^{m+2+\varepsilon}$, with a constant controlled by finitely many initial seminorms. The proof combines crude long-period conservation-law bounds, finite high-order linear combinations of the commuting resolvent flows of Killip and Vi\c{s}an, and exponential localization of the Green function. Comparing periodic truncations of different periods yields a summable spatial approximation estimate without any finite total mass assumption. As consequences we obtain quantitative spatial locality, persistence of smooth Bohr almost periodicity, a finite-regularity classical existence result, and global well-posedness in high-regularity quasi-periodic Sobolev spaces.
\end{abstract}
\maketitle

\section{Introduction}\label{sec:introduction}

We consider the Cauchy problem for the Korteweg--de Vries equation
\begin{equation}\label{eq:kdv}
 \partial_tu=-\partial_x^3u+6u\partial_xu,\qquad
 u(0,x)=f(x),\qquad x\in\R.
\end{equation}
The equation was introduced by Korteweg and de Vries \cite{KdV1895} as a model for long waves in shallow water. Its complete integrability was discovered through the numerical experiments of Zabusky and Kruskal \cite{ZK}, the inverse-scattering method of Gardner, Greene, Kruskal and Miura \cite{GGKM}, and the Lax pair \cite{Lax}; the same integrable structure underlies the periodic theory used in this paper.

Our concern is the Cauchy problem for smooth bounded data that need not decay at infinity and need not be periodic or almost periodic. More precisely, we work in the Fr\'echet space
\[
 \Cb\infty(\R)=\{f\in C^\infty(\R):\partial_x^jf\in L^\infty(\R)\ \text{for every }j\ge0\},
\]
equipped with the seminorms $\|f\|_{\Cb m}=\sum_{j=0}^m\|\partial_x^jf\|_{L^\infty(\R)}$. We prove global well-posedness and quantitative continuity of the flow in this topology, together with persistence of Bohr almost periodicity, a finite-regularity classical theory for $W^{72,\infty}$ data, and a global well-posedness theorem for the full quasi-periodic phase problem.

The Cauchy problem is well developed in $L^2$-based Sobolev spaces on the line and on the circle. On the line, Fourier restriction and modified energy methods give global well-posedness in $H^s(\R)$ for $s>-3/4$ \cite{CKSTT}, and Killip and Vi\c{s}an \cite{KV} proved global well-posedness in $H^{-1}$; the same paper supplies the classical smooth periodic theory on the circle. On the circle, the Fourier restriction method of Bourgain \cite{Bourgain} and the integrable structure give a complete smooth periodic theory. These results control global Sobolev or conserved norms, which are adapted to decaying or periodic data. For a bounded profile with no spatial decay and no recurrence, such global norms do not provide uniform control on a fixed physical interval: a long-circle approximation alone does not resolve the issue, because the normalized $L^2$ norm of a localized profile tends to zero as the period grows, while for non-decaying data the unnormalized mass may grow without bound.

Several theories address particular non-decaying or bounded classes. Inverse scattering handles broad one-sided decay classes \cite{Rybkin}, and \cite{Menikoff} treats particular unbounded classes. For quasi-periodic data, Damanik and Goldstein \cite{DG} proved global existence under smallness and Diophantine conditions. Chapouto, Killip and Vi\c{s}an \cite{CKV} established unconditional uniqueness of bounded weak-* continuous distributional solutions and produced almost periodic data whose bounded evolution loses spatial almost periodicity. Their uniqueness theorem requires no decay assumption, but it does not construct a bounded solution for an arbitrary bounded datum. We construct such a solution for every smooth profile with bounded derivatives, and more generally obtain a finite-regularity classical solution for $W^{72,\infty}$ data, without any decay, periodicity, smallness, or arithmetic assumption.

The proof retains the periodic integrable structure while localizing it before taking the long-period limit. On a circle of period $P$, the polynomial KdV Hamiltonians $H_0,\ldots,H_M$ give the crude bounds
\[
 \|u\|_{\Cb m}\le C_{B,m}P^{(m+2)/3},\qquad 0\le m<M,
\]
which define the a priori class on which the comparison takes place, although these bounds grow with $P$ and are not sufficient by themselves. The key input is the family of commuting resolvent flows of Killip and Vi\c{s}an \cite{KV}. After removing a translation, the vector field $X_\sigma$ is exponentially localized on spatial scale $\sigma^{-1}$. A finite linear combination
\[
 Y_{\kappa,N}=\sum_{i=1}^N b_iX_{c_i\kappa},
 \qquad
 \sum_{i=1}^N b_i=1,\qquad
 \sum_{i=1}^N b_ic_i^{-2j}=0\quad(1\le j<N),
\]
cancels the first $N-1$ high-energy correction terms to the KdV vector field. At spatial scale $R$ and spectral parameter $\kappa=KR^a$ with $1/3<a<1/2$, the approximation error on the crude energy class is $O(L^5(\kappa/L)^{-2N})=O(R^{-A})$, where $L=R^{1/3}$ and $A=2N(a-1/3)-5/3$. For fixed $T$, the spatial localization gain $e^{-c\kappa R}$ dominates the stability loss $e^{CT\kappa^3}$ for large $R$. The resulting comparison of periodic solutions with different periods,
\[
 \sup_{|t|\le T}\|u(t)-p(t)\|_{C^0([-2,2])}
 \le C\bigl(TR^{-A}+\exp(-cR^{1+a}+C'TR^{3a}+C''R^a)\bigr),
\]
is summable along dyadic scales for $A>0$. Centered periodic truncation and summation therefore construct the full-line solution without assumptions at either infinity, and choosing the first scale as a function of $T$ yields the polynomial growth bound \eqref{eq:growth}. The comparison also gives quantitative spatial locality and, combined with a periodic energy estimate, stability; persistence of Bohr almost periodicity follows from equivariance of the flow on translation hulls. Fixing the truncation order and interpolating the resulting rate against the crude high-order bound gives the finite-regularity result.

For quasi-periodic data, physical derivatives alone do not control phase derivatives because the multiplier $\omega\cdot n$ may vanish or be arbitrarily small. We compare physical restrictions on expanding windows to obtain a uniform phase gradient, including in resonant directions, and close a same-order Sobolev energy estimate. Comparing the cubic dispersive symbols gives joint continuity in frequency without any Diophantine condition. The threshold $s>\nu/2+80$ in \autoref{thm:phase} is not claimed to be optimal.

\subsection{Notation and main results}

For integers $m\ge0$, set
\[
 \|f\|_{\Cb m}=\sum_{j=0}^m\|\partial_x^jf\|_{L^\infty(\R)},
 \qquad
 \Cb\infty(\R)=\bigcap_{m\ge0}\Cb m(\R).
\]
The seminorms $\|\cdot\|_{\Cb m}$ define the Fr\'echet topology on $\Cb\infty(\R)$; a bounded set is bounded in every seminorm. For $P>0$ and $1\le p<\infty$, set
\[
 \|F\|_{L^p(0,P)}^p=\int_0^P|F(x)|^p\,dx,
 \qquad
 \|F\|_{H^k(0,P)}^2=\sum_{j=0}^k\|\partial_x^jF\|_{L^2(0,P)}^2.
\]
All data and solutions in physical space are real. All integrals over a physical period and all physical Sobolev norms are unnormalized. Phase-space integrals and norms are normalized.

The main physical-space result is the following.

\begin{theorem}[Global smooth flow]\label{thm:physical}
For every $f\in\Cb\infty(\R;\R)$, \eqref{eq:kdv} has a unique solution in
\[
 C^\infty(\R_t;\Cb\infty(\R_x)).
\]
On every bounded time interval it is also unique among bounded distributional solutions with weak-* continuous $L^\infty$ time representative. Writing $\Phi^tf$ for the solution, the map
\[
 f\longmapsto\Phi^\cdot f:\Cb\infty(\R)\longrightarrow C([-T,T];\Cb\infty(\R))
\]
is continuous and maps bounded sets to bounded sets for every $T<\infty$. The operators $\Phi^t$ form a jointly continuous group and commute with translations.

More quantitatively, for every $m\ge0$ and $\varepsilon>0$ there is a finite integer $M=M(m,\varepsilon)$ such that, whenever $\|f\|_{\Cb M}\le B$,
\begin{equation}\label{eq:growth}
 \|\Phi^tf\|_{\Cb m}\le C_{m,\varepsilon,B}(1+|t|)^{m+2+\varepsilon},
 \qquad t\in\R.
\end{equation}
\end{theorem}

\begin{theorem}[Stability and spatial locality]\label{thm:stability}
Let $m\ge0$, $T>0$, and $0<\alpha<1$. For some finite $M=M(m,\alpha)$, if $f,g\in\Cb\infty(\R)$ and $\|f\|_{\Cb M}+\|g\|_{\Cb M}\le B$, then
\begin{equation}\label{eq:stability}
 \sup_{|t|\le T}\|\Phi^tf-\Phi^tg\|_{\Cb m}
 \le C_{m,\alpha,B,T}\|f-g\|_{\Cb{m+1}}^\alpha.
\end{equation}
For each $p>0$ there is a finite $M=M(m,p)$ such that, under the same type of bound on the data and if $f=g$ on $[y-R,y+R]$ with $R\ge1$,
\begin{equation}\label{eq:locality}
 \sup_{|t|\le T}|\partial_x^m(\Phi^tf-\Phi^tg)(y)|
 \le C_{m,p,B,T}R^{-p}.
\end{equation}
On bounded subsets of $\Cb\infty(\R)$ equipped with the $C_{\rm loc}^\infty(\R)$ topology, the flow is continuous into $C([-T,T];C_{\rm loc}^\infty(\R))$.
\end{theorem}

\begin{corollary}[Spatial almost periodicity]\label{cor:ap}
If $f\in\Cb\infty(\R)$ is Bohr almost periodic in space, then so is $\Phi^tf$ for every $t\in\R$. The spatial translation hull is transported by a homeomorphism. In particular, smooth limit-periodic data with bounded derivatives remain limit-periodic, and the additive group generated by the Bohr frequencies is preserved.
\end{corollary}

\begin{theorem}[Finite-regularity existence]\label{thm:finite}
For every real $f\in W^{72,\infty}(\R)$ (with its continuous representative), there is a unique global bounded-on-compact-time-intervals classical solution in
\[
 C(\R;\Cb3)\cap C^1(\R;\Cb0).
\]
On bounded $W^{72,\infty}$ sets the solution map is continuous from $\Cb4$ to $C([-T,T];\Cb3)$. In particular, for $f\in\Cb{72}$ this gives a finite-regularity classical existence and stability result, not a same-order $\Cb{72}$ well-posedness theorem.
\end{theorem}

The same method gives a phase-space theorem, stronger than preservation of spatial quasi-periodicity alone. Let $\nu\ge1$, $\omega\in\R^\nu$, $\T^\nu=(\R/2\pi\Z)^\nu$, and write $\partial_\omega=\omega\cdot\nabla_\theta$. Use the normalized Haar measure $d\mu$ on $\T^\nu$ and
\[
 \|v\|_{H^s}^2=\sum_{n\in\Z^\nu}\langle n\rangle^{2s}|\widehat v(n)|^2,
 \qquad \langle n\rangle=(1+|n|^2)^{1/2}.
\]

\begin{theorem}[Quasi-periodic phase flow]\label{thm:phase}
Let $\nu\ge1$ be an integer and $s>\nu/2+80$ an integer. For every $\omega\in\R^\nu$ and $v_0\in H^s(\T^\nu;\R)$, the equation
\begin{equation}\label{eq:phase}
 v_t=-\partial_\omega^3v+6v\partial_\omega v,\qquad v(0)=v_0,
\end{equation}
has a unique global solution in $C(\R;H^s)\cap C^1(\R;H^{s-3})$. Denote its trajectory by $\Phi_\omega(v_0)$. For every $T<\infty$ the map
\[
 (\omega,v_0)\longmapsto \Phi_\omega(v_0):C([-T,T];H^s)
\]
is continuous and maps bounded sets to bounded sets. At each fixed $\omega$ the flow is a group. The restriction $u(t,x)=v(t,\omega x)$ agrees with the bounded classical physical evolution constructed here, including resonant frequencies and $\omega=0$.
\end{theorem}

\paragraph{Organization.}
Section~\ref{sec:long-period-bounds} records the finite conservation laws and long-period bounds. Section~\ref{sec:resolvent-flows} constructs the commuting resolvent flows and their common energy class, Section~\ref{sec:commuting-approximations} the high-order commuting approximations, Section~\ref{sec:comparison} the period-independent spatial comparison, and Section~\ref{sec:construction} the full-line construction and time-growth bounds. Section~\ref{sec:stability-locality-ap} treats stability, locality and almost periodicity, Section~\ref{sec:finite-regularity} the finite-regularity classical existence theory, Section~\ref{sec:phase} the quasi-periodic phase flow. All constants are independent of physical periods unless explicitly indicated. The Lean formalization and its precise scope are described in the final section.

\section{Finite conservation laws and long-period bounds}\label{sec:long-period-bounds}

The polynomial KdV Hamiltonians are normalized by
\begin{equation}\label{eq:hamiltonians}
 H_j(u)=\frac12\int_0^P(\partial_x^ju)^2\,dx
 +\sum_{r=3}^{j+2}\ \sum_{\substack{a_i\ge0\\ \sum_{i=1}^r a_i=2(j+2-r)}}
 c_{j,a}\int_0^P\prod_{i=1}^r\partial_x^{a_i}u\,dx.
\end{equation}
In particular, $H_0=\frac12\int_0^Pu^2$ and $H_1=\int_0^P(\frac12u_x^2+u^3)$. Integration by parts lets every nonlinear monomial be taken with $a_i\le j-1$. Their conservation follows from the auxiliary flows in Section~\ref{sec:resolvent-flows}. We first record the quantitative consequences.

\begin{lemma}[Long-period energy class]\label{lem:energy}
Let $P\ge1$, $M\ge1$, and let $u$ be a smooth real $P$-periodic function with the same $H_0,\ldots,H_M$ as $u_0$, where $\|u_0\|_{\Cb M}\le B$. With $A=2+\|u\|_\infty$, one has
\begin{align}
 A&\le C_BP^{2/3},\label{eq:energy-bound}\\
 \|\partial_x^ju\|_{L^2(0,P)}^2&\le C_{B,j}PA^j,\qquad 0\le j\le M,\label{eq:l2-bound}\\
 \|\partial_x^ju\|_\infty&\le C_{B,j}P^{(j+2)/3},\qquad 0\le j<M.\label{eq:derivative-bound}
\end{align}
\end{lemma}
\begin{proof}
The initial Hamiltonians have size at most $C_{B,j}P$. The first two give
\[
 \|u\|_{L^2(0,P)}^2\le CP,\qquad \|u_x\|_{L^2(0,P)}^2\le CPA.
\]
For every smooth periodic $h$, integrate the derivative of $|h|^2$ from a point where $|h|^2$ does not exceed its mean:
\begin{equation}\label{eq:one-d-sobolev}
 \|h\|_\infty^2\le P^{-1}\|h\|_{L^2(0,P)}^2
 +2\|h\|_{L^2(0,P)}\|h_x\|_{L^2(0,P)}.
\end{equation}
Consequently $A^2\le C+CPA^{1/2}$, which proves \eqref{eq:energy-bound}.

For \eqref{eq:l2-bound}, induct on $j$. A nonlinear term of $H_j$ with $r$ factors has derivative order
\[
 2\ell=2(j+2-r),\qquad \ell\le j-1.
\]
If one derivative order exceeds $\ell$, integrate by parts until all orders are at most $\ell$; the remaining orders stay at most $\ell$, since their sum is initially at most $2\ell$. For $\ell\ge1$ the homogeneous interpolation inequality on the period is
\[
 \|\partial_x^au\|_{L^{2\ell/a}(0,P)}
 \le C_\ell\|u\|_\infty^{1-a/\ell}\|\partial_x^\ell u\|_{L^2(0,P)}^{a/\ell},
 \qquad 0\le a\le\ell,
\]
with the convention $2\ell/0=\infty$. Its constant is independent of $P$: with $Y_a=\|\partial_x^au\|_{L^{2\ell/a}(0,P)}$, integration by parts and H\"older give
\[
 Y_a^2\le\left(\frac{2\ell}{a}-1\right)Y_{a-1}Y_{a+1},
 \qquad 1\le a<\ell,
\]
and discrete interpolation between the endpoints gives the claim; the zero endpoint cases are direct.

By H\"older and the induction hypothesis, the nonlinear integral is at most
\[
 CA^{r-2}\|\partial_x^\ell u\|_{L^2(0,P)}^2
 \le CPA^{r-2+\ell}=CPA^j.
\]
For $\ell=0$ use two $L^2$ factors. Solving for the leading quadratic term of $H_j$ proves \eqref{eq:l2-bound}. Applying \eqref{eq:one-d-sobolev} to $h=\partial_x^ju$ yields
\[
 \|\partial_x^ju\|_\infty^2\le C(A^j+PA^{j+1/2}),
\]
which gives \eqref{eq:derivative-bound}.
\end{proof}

A period smaller than one may be repeated to obtain a period in $[1,2]$; physical supremum norms and the solution are unchanged.

\section{Resolvent flows and their common energy class}\label{sec:resolvent-flows}

For a bounded real potential $u$ and $\sigma>0$ with $\|u\|_\infty<\sigma^2$, define on the line
\[
 R_\sigma(u)=(-\partial_x^2+u+\sigma^2)^{-1},
 \qquad
 g_\sigma(u)(x)=G_{u,\sigma}(x,x),
\]
where $G_{u,\sigma}$ is the integral kernel. Even for periodic $u$ this is the full-line resolvent, not the circle resolvent. Following \cite{KV}, set
\begin{equation}\label{eq:resolvent-fields}
 X_\sigma(u)=16\sigma^5\partial_xg_\sigma(u)+4\sigma^2u_x,
 \qquad
 X(u)=-u_{xxx}+6uu_x.
\end{equation}
We record the finite-order Hamiltonian identities and continuation needed for large periods.

\subsection{Hamiltonian identities}
Write $R_{0,\sigma}=(-\partial_x^2+\sigma^2)^{-1}$ and use the trace per physical period
\[
 \tr_PK=\int_0^PK(x,x)\,dx
\]
for periodic kernels. The free kernel is $(2\sigma)^{-1}e^{-\sigma|x-y|}$. Set
\begin{equation}\label{eq:alpha}
 \alpha_\sigma(u)=\sum_{\ell\ge2}\frac{(-1)^\ell}{\ell}\tr_P[(R_{0,\sigma}u)^\ell].
\end{equation}
Using one free kernel in $L^\infty$ and the other $\ell-1$ in $L^1$ gives
\[
 \left|\tr_P[(R_{0,\sigma}u)^\ell]\right|
 \le \frac{P}{2\sigma}\,\sigma^{-2(\ell-1)}\|u\|_\infty^\ell
 =\frac{P\sigma}{2}\left(\frac{\|u\|_\infty}{\sigma^2}\right)^\ell.
\]
Thus the series and its variations converge locally uniformly on the open amplitude ball. Cyclicity follows from simultaneous periodicity and absolute integrability: after moving the base point of the integral, partition the line into translated fundamental periods and shift all variables together. The variational derivative is therefore
\begin{equation}\label{eq:variation}
 \frac{\delta\alpha_\sigma}{\delta u}=\frac{1}{2\sigma}-g_\sigma(u).
\end{equation}
For the Gardner bracket $\{F,H\}=\int_0^P(\delta F/\delta u)\partial_x(\delta H/\delta u)\,dx$, the Hamiltonian $-16\sigma^5\alpha_\sigma+4\sigma^2H_0$ generates $X_\sigma$.

Let $J_u=-\partial_x^3+4u\partial_x+2u_x$, a skew-adjoint differential expression on periodic functions. The differentiated diagonal Green identity is
\begin{equation}\label{eq:green-identity}
 J_ug_\sigma=-4\sigma^2g_\sigma'.
\end{equation}
Indeed, the diagonal is a constant multiple of the product of the two solutions of $v''=(u+\sigma^2)v$ decaying at the opposite infinities; differentiating their product three times gives the identity. For two distinct admissible parameters $\lambda,\sigma$, skew-adjointness and integration by parts give
\[
 4\sigma^2\int_0^Pg_\lambda'g_\sigma\,dx
 =\int_0^Pg_\lambda J_ug_\sigma\,dx
 =4\lambda^2\int_0^Pg_\lambda'g_\sigma\,dx.
\]
Hence $\{\alpha_\lambda,\alpha_\sigma\}=0$. Translation invariance gives $\{H_0,\alpha_\sigma\}=0$. Since $J_uu=\partial_x(-u_{xx}+3u^2)$, skew-adjointness, \eqref{eq:green-identity}, and $\int_0^Pug_\sigma'=0$ yield
\[
 \int_0^P(-u_{xx}+3u^2)g_\sigma'\,dx
 =\int_0^PuJ_ug_\sigma\,dx=0.
\]
Thus $H_1$ commutes with $\alpha_\sigma$ as well. All identities hold on the corresponding open resolvent domains.

\subsection{Finite trace expansion}
The polynomial structure in \eqref{eq:hamiltonians} and its conservation follow from a finite high-energy expansion of \eqref{eq:alpha}. In the $\ell$-factor term, write $z_0=z_\ell=0$ and scale the remaining kernel differences by $\sigma$:
\[
 \frac{(-1)^\ell}{\ell\,2^{\ell}\sigma^{2\ell-1}}
 \int_0^P\int_{\R^{\ell-1}}e^{-\sum_{i=0}^{\ell-1}|z_{i+1}-z_i|}
 u(x)\prod_{i=1}^{\ell-1}u(x+z_i/\sigma)\,dz\,dx.
\]
Every polynomial moment of the kernel is finite, and odd total Taylor orders integrate to zero. For fixed smooth periodic $u$ and every integer $M\ge1$,
\begin{equation}\label{eq:alpha-expansion}
 \alpha_\sigma(u)=\sum_{j=0}^M\frac{(-1)^j}{4^{j+1}\sigma^{2j+3}}H_j(u)
 +O_{P,u,M}(\sigma^{-2M-5}).
\end{equation}
Indeed, with $q=\|u\|_\infty/\sigma^2$, the tail $\ell\ge M+3$ is bounded by $P\sigma q^{M+3}/(2(1-q))=O_{P,u,M}(\sigma^{-2M-5})$. For $2\le\ell\le M+2$, expand the product to order $2(M+2-\ell)+1$; the first omitted order contributes $O(\sigma^{-2M-5})$. A contribution to $\sigma^{-2j-3}$ with $\ell$ factors has total derivative order $2(j+2-\ell)$.

The quadratic term is
\[
 \frac{1}{8\sigma^2}\int_0^P\int_\R e^{-2\sigma|y|}u(x)u(x+y)\,dy\,dx.
\]
Integration by parts shows that its coefficient at $\sigma^{-2j-3}$ is $(-1)^j(8\cdot4^j)^{-1}\|\partial_x^ju\|_{L^2(0,P)}^2$. The cubic contribution to the coefficient of $\sigma^{-5}$ is $-\frac1{16}\int_0^P u^3\,dx$, since
\[
 \int_{\R^2}e^{-|z_1|-|z_2-z_1|-|z_2|}\,dz=\frac32.
\]
This verifies the normalization. Integration by parts, as in \autoref{lem:energy}, gives the derivative-order assertion in \eqref{eq:hamiltonians}.

On any compact time subinterval of a smooth trajectory of KdV or one of the auxiliary flows, $\alpha_\sigma$ is conserved for all sufficiently large $\sigma$ by the Hamiltonian identities. Comparing \eqref{eq:alpha-expansion} at two times and extracting coefficients successively proves conservation of each $H_j$. No uniform remainder over the whole energy class is used, and no infinite-series identity for the hierarchy is asserted.

\subsection{Continuation and commutativity}

\begin{proposition}\label{prop:resolvent-flow}
Let $u_0$ be smooth real $P$-periodic, $P\ge1$, and $\|u_0\|_{\Cb M}\le B$ with $M\ge1$. If $\sigma^2\ge4C_BP^{2/3}$ with $C_B$ as in \eqref{eq:energy-bound} (enlarged if necessary), then the flow $\Phi^t_{P,\sigma}$ of $X_\sigma$ exists globally along the smooth energy class of $u_0$, preserves every $H_j$, and commutes with the KdV flow and every other such admissible resolvent flow. This includes compositions and inverses of finitely many such flows; the original energy values control every intermediate state.
\end{proposition}
\begin{proof}
Remove the translation term from \eqref{eq:resolvent-fields}. The remaining vector field $F_\sigma=16\sigma^5g_\sigma'$ is analytic on the open amplitude ball in $C(\R/P\Z)$: differentiating the exterior kernel in the Neumann series costs at most a factor $\sigma$, and dominated convergence gives continuity of the differentiated integrals. The same geometric series with polynomial weights in its index bounds all Fr\'echet derivatives on smaller balls. The local Banach-space flow $\Gamma_\sigma^t$ is translation-equivariant. For smooth $u$, smooth ODE dependence makes $(a,h)\mapsto\Gamma_\sigma^a(u(\cdot+h))$ smooth with values in $C(\R/P\Z)$. By equivariance, its $h$-derivatives at $h=0$ are the spatial derivatives of $\Gamma_\sigma^a u$. Taking mixed derivatives in $(a,h)$ therefore gives smooth time dependence in every $C^k(\R/P\Z)$. Restoring translations gives the local flow of $X_\sigma$.

Conservation of all $H_j$ and \autoref{lem:energy} keep the amplitude at most $\sigma^2/4$. Uniform bounds on the vector field and its derivative on the smaller ball yield global continuation in both time directions. The same argument applies to every smooth state with the prescribed energy values.

The Hamiltonian identities give vanishing Lie brackets on smooth potentials by differentiating the brackets, using the constant Poisson operator $\partial_x$ and symmetry of Hamiltonian second variations. In particular, $DX\,F_\sigma=DF_\sigma\,X$. The time regularity in $C^3$ just proved allows the chain rule for $X:C^3(\R/P\Z)\to C(\R/P\Z)$. Along a smooth ODE trajectory, both $D\Gamma_\sigma^a(u)[X(u)]$ and $X(\Gamma_\sigma^au)$ satisfy the same linear equation in $C(\R/P\Z)$ with the same initial value, hence coincide. Thus $\Gamma_\sigma^a$ pushes the KdV vector field forward to itself, and classical periodic uniqueness gives commutativity. The same argument for two resolvent vector fields applies in their common domain. Removed translations commute with every flow, and conservation along compositions follows by iteration.
\end{proof}

\section{High-order commuting approximations}\label{sec:commuting-approximations}

\begin{lemma}[Finite high-energy expansion]\label{lem:high-energy}
Fix an integer $N\ge1$. There are differential polynomials $V_1,\ldots,V_{N-1}$ such that if $h$ is real, $\|h\|_{\Cb{2N+3}}\le B_*$, and $\sigma\ge\sigma_0(B_*,N)$, then
\begin{equation}\label{eq:high-energy}
 X_\sigma(h)=X(h)+\sum_{j=1}^{N-1}\sigma^{-2j}V_j(h)+O_{B_*,N}(\sigma^{-2N})
 \qquad\text{in }L^\infty(\R).
\end{equation}
The constants do not depend on a period.
\end{lemma}
\begin{proof}
The Neumann series for the diagonal, in scaled kernel variables, reads
\[
 g_\sigma(h)(x)=\frac{1}{2\sigma}
 +\sum_{\ell\ge1}\frac{(-1)^\ell}{2^{\ell+1}\sigma^{2\ell+1}}
 \int_{\R^\ell}e^{-L(z)}\prod_{i=1}^\ell h(x+z_i/\sigma)\,dz,
\]
where
\[
 L(z)=|z_1|+\sum_{i=1}^{\ell-1}|z_{i+1}-z_i|+|z_\ell|.
\]
Here the exterior derivative falls only on the potentials. After multiplication by $16\sigma^5$, the differentiated tail $\ell\ge N+2$ is $O_{B_*,N}(\sigma^{-2N})$, by the kernel $L^1$ and $L^\infty$ bounds and the bound on $h_x$.

In each term $1\le\ell\le N+1$, expand the differentiated product to order $2(N+1-\ell)+1$ in $\sigma^{-1}$. The next Taylor order is $2(N+2-\ell)$, and the exterior derivative costs one additional derivative; at most $2N+3$ derivatives of $h$ are needed. The finite kernel moments bound the remainder by
\[
 C\sigma^{4-2\ell}\sigma^{-2(N+2-\ell)}=C\sigma^{-2N}.
\]
Odd orders vanish by symmetry. Direct integration in the first two terms gives
\[
 g_\sigma(h)=\frac{1}{2\sigma}-\frac{h}{4\sigma^3}
 +\frac{3h^2-h_{xx}}{16\sigma^5}+\cdots.
\]
The first nonconstant term cancels $4\sigma^2h_x$ in \eqref{eq:resolvent-fields}, and the next gives $X(h)$. The remaining coefficients are differential polynomials, proving \eqref{eq:high-energy}.
\end{proof}

Choose $c_i=i$ for $1\le i\le N$, and real coefficients $b_i$ by the invertible Vandermonde system
\begin{equation}\label{eq:vandermonde}
 \sum_{i=1}^Nb_i=1,\qquad
 \sum_{i=1}^Nb_ic_i^{-2j}=0\quad(1\le j<N).
\end{equation}
Define the vector field and its periodic flow by
\begin{equation}\label{eq:approximation-flow}
 Y_{\kappa,N}=\sum_{i=1}^Nb_iX_{c_i\kappa},
 \qquad
 \Xi^t_{P,\kappa,N}
 =\Phi^{b_Nt}_{P,c_N\kappa}\circ\cdots\circ\Phi^{b_1t}_{P,c_1\kappa}.
\end{equation}
Here $\Phi^t_P$ denotes the smooth KdV flow on $P$-periodic data. \autoref{prop:resolvent-flow} ensures that these flows commute and are defined on the required energy class; negative coefficients cause no problem. By \eqref{eq:high-energy} and \eqref{eq:vandermonde}, on a bounded $\Cb{2N+3}$ class,
\[
 \|X(u)-Y_{\kappa,N}(u)\|_\infty\le C\kappa^{-2N},\qquad \kappa\to\infty.
\]

\begin{proposition}[Difference flow on a long-period class]\label{prop:difference-flow}
Let $R\ge1$, $1\le P\le16R$, $1/3<a<1/2$, $N\ge1$. Put $M\ge2N+4$ and suppose $u_0$ is smooth, real, and $P$-periodic with $\|u_0\|_{\Cb M}\le B$. For sufficiently large $K=K(B,N,M)$, set $\kappa=KR^a$. Then
\begin{equation}\label{eq:difference-flow}
 \|\Phi^t_Pu_0-\Xi^t_{P,\kappa,N}u_0\|_\infty
 \le C_{B,N,M}|t|R^{-A},
 \qquad A=2N(a-1/3)-5/3.
\end{equation}
\end{proposition}
\begin{proof}
Work on the entire energy class of $u_0$ through order $M$. Set $L=R^{1/3}$ and $h(y)=L^{-2}u(y/L)$. \autoref{lem:energy} gives $\|h\|_{\Cb{2N+3}}\le C_{B,N,M}$ independently of $R$. The full-line kernel scaling gives
\[
 g_\kappa(u)(x)=L^{-1}g_{\kappa/L}(h)(Lx),
\]
and hence
\[
 X(u)(x)=L^5X(h)(Lx),\qquad X_\kappa(u)(x)=L^5X_{\kappa/L}(h)(Lx).
\]
The same relation holds for the linear combination $Y$. Since $\kappa/L=KR^{a-1/3}$, the high-energy bound gives
\[
 \|X(u)-Y_{\kappa,N}(u)\|_\infty
 \le CL^5(\kappa/L)^{-2N}=CR^{-A}.
\]
Choose $K$ so that \autoref{prop:resolvent-flow} applies to every $c_i\kappa$, using $P\le16R$. The difference flow $\Psi^s=\Phi^s_P\circ\Xi^{-s}_{P,\kappa,N}$ is generated by $X-Y_{\kappa,N}$ by commutativity. For fixed $t$, the path $s\mapsto\Psi^s(\Xi^t_{P,\kappa,N}u_0)$ stays on the same energy class. Its endpoints at $s=0,t$ are the two states in \eqref{eq:difference-flow}; integration proves the bound without a Lipschitz loss.
\end{proof}

\section{Spatial comparison independent of the period}\label{sec:comparison}

\begin{lemma}[Localized resolvent stability]\label{lem:resolvent-stability}
If real bounded smooth $u,p$ satisfy $\|u\|_\infty,\|p\|_\infty\le\sigma^2/2$, then, with $b=1/\sqrt2$,
\begin{align}
 |G_{u,\sigma}(x,y)|&\le C\sigma^{-1}e^{-b\sigma|x-y|},
 &|\partial_xG_{u,\sigma}(x,y)|&\le Ce^{-b\sigma|x-y|},\label{eq:kernel-bound}\\
 |\partial_x(g_\sigma(u)-g_\sigma(p))(x)|
 &\le C\sigma^{-1}\int_\R e^{-2b\sigma|x-z|}|u(z)-p(z)|\,dz.\label{eq:green-difference}
\end{align}
The derivative kernel bound holds off the diagonal, and the same kernel bounds hold for $p$.
\end{lemma}
\begin{proof}
Taking absolute values term by term in the Neumann series gives the kernel of $(-\partial_x^2+\sigma^2/2)^{-1}$ as a majorant. Differentiating the first exterior free kernel costs at most a factor $\sigma$; this proves \eqref{eq:kernel-bound}.

The resolvent identity gives
\[
 g_\sigma(u)(x)-g_\sigma(p)(x)
 =-\int_\R G_{u,\sigma}(x,z)(u-p)(z)G_{p,\sigma}(z,x)\,dz.
\]
Differentiate both exterior endpoints, using symmetry of the kernels and \eqref{eq:kernel-bound}. The possible jump in the kernel derivatives on the diagonal occurs on a null set of the integral; dominated convergence (or weak differentiation followed by continuity) justifies the resulting derivative. This gives \eqref{eq:green-difference}.
\end{proof}

\begin{proposition}[Quantitative comparison of two periods]\label{prop:period-comparison}
Fix the parameters of \autoref{prop:difference-flow}. Let $u_0,p_0$ be smooth real periodic functions, possibly of different periods in $[1,16R]$, with $\Cb M$ norms at most $B$. Suppose $u_0=p_0$ on $[-R,R]$. Let $u(t),p(t)$ be the respective KdV solutions. There are positive constants $C,c,C',C''$ depending only on the fixed parameters and $B$ such that
\begin{equation}\label{eq:period-c0}
 \sup_{|t|\le T}\|u(t)-p(t)\|_{C^0([-2,2])}
 \le C\bigl(TR^{-A}+\exp(-cR^{1+a}+C'TR^{3a}+C''R^a)\bigr).
\end{equation}
Consequently, for $m\ge0$, $p_*>0$, $1/3<a<1/2$, one can choose $N,M$ and $C_0,C_1$ such that if
\begin{equation}\label{eq:scale-condition}
 R\ge C_0(1+T)^{1/(1-2a)},
\end{equation}
then
\begin{equation}\label{eq:period-cm}
 \sup_{|t|\le T}\|u(t)-p(t)\|_{C^m([-1,1])}
 \le C_1(1+T)R^{-p_*}.
\end{equation}
For fixed $T$, the latter holds for all $R\ge1$ with $C_{m,p_*,B,T}R^{-p_*}$ on the right.
\end{proposition}
\begin{proof}
Use the same $\kappa=KR^a$ and coefficients for the approximate flows of both initial states. The amplitude bound \eqref{eq:energy-bound} and \autoref{prop:resolvent-flow} ensure that the kernel hypotheses hold along both approximate trajectories. Fix $0<\eta<b$ and set
\[
 \|w\|_{\eta,\kappa}=\sup_{x\in\R}e^{-\eta\kappa|x|}|w(x)|.
\]
Applying \eqref{eq:green-difference} with $\sigma=c_i\kappa$, and using $|z|-|x|\le|z-x|$, gives
\[
 \|16\sigma^5\partial_x(g_\sigma(u)-g_\sigma(p))\|_{\eta,\kappa}
 \le C\sigma^4\|u-p\|_{\eta,\kappa}
 \int_\R e^{-(2b\sigma-\eta\kappa)|z|}\,dz
 \le C_N\kappa^3\|u-p\|_{\eta,\kappa}.
\]
The translation part of $Y_{\kappa,N}$ is $c_*\partial_x$ with $c_*=4\kappa^2\sum_ib_ic_i^2$. In the common moving frame removing this term, the remaining vector field has Lipschitz constant at most $C_N\kappa^3$, with the coefficients $b_i$ absorbed into $C_N$. All kernels and weights are on the line, so the estimate does not require equal periods. The initial weighted distance is at most $2Be^{-\eta\kappa R}$. Gronwall in either time direction gives a weighted distance at most
\[
 2Be^{-\eta\kappa R+C_N\kappa^3|t|}.
\]
Returning to the original frame on $[-2,2]$ costs a factor $e^{\eta\kappa(2+|c_*|T)}$. Combining with \eqref{eq:difference-flow} gives \eqref{eq:period-c0}.

Under \eqref{eq:scale-condition}, taking $C_0$ sufficiently large bounds the exponential in \eqref{eq:period-c0} by $e^{-c'R^{1+a}}$. For a prescribed $A_*>0$, choose $N$ with $A\ge A_*$; then the $C^0$ comparison is bounded by $C(1+T)R^{-A_*}$. For derivatives fix $k>m$ and take $M\ge k+1$ in addition to $M\ge2N+4$. By \autoref{lem:energy},
\[
 \|u-p\|_{C^k([-2,2])}\le CR^{(k+2)/3}.
\]
Interpolation on nested fixed intervals gives, for $0\le j\le m$,
\[
 \|\partial_x^jw\|_{C^0([-1,1])}
 \le C\bigl(\|w\|_{C^0([-2,2])}
 +\|w\|_{C^0([-2,2])}^{1-j/k}\|w\|_{C^k([-2,2])}^{j/k}\bigr).
\]
With $w=u-p$, the second term is at most
\[
 C(1+T)^{1-j/k}R^{-A_*(1-j/k)+j(k+2)/(3k)}.
\]
Choose $A_*$ so that $A_*(1-j/k)-j(k+2)/(3k)\ge p_*$ for all $j\le m$, and $A_*\ge p_*$. This gives \eqref{eq:period-cm} for $R$ above the scale threshold. For $R$ below it at fixed $T$, the crude bounds absorb the remaining bounded interval into the constant.
\end{proof}

\begin{remark}[A fixed finite-order version]\label{rem:fixed-order}
The choice $a=5/12$, $N=34$ gives $A=4$ in \eqref{eq:difference-flow}, with $M=72$. Interpolating the resulting fixed-time $C^0$ bound $CR^{-4}$ against the crude $C^6$ bound $CR^{8/3}$ gives a $C^3([-1,1])$ comparison bounded by $C_{B,T}R^{-2/3}$. This uses only a uniform initial $\Cb{72}$ bound. We retain this choice for \autoref{thm:finite} and \autoref{thm:phase}.
\end{remark}

\section{Construction on the line and time-growth bounds}\label{sec:construction}

Fix a real cutoff $\beta\in C_c^\infty((-2,2))$ equal to one on $[-1,1]$. For $f\in\Cb\infty$, $y\in\R$, and $R\ge1$, define the $8R$-periodic datum
\begin{equation}\label{eq:truncated-datum}
 f_R^y(x)=\beta(x/R)f(y+x),\qquad x\in[-4R,4R],
 \qquad u_R^y(t)=\Phi^t_{8R}f_R^y.
\end{equation}
The support of the cutoff makes this a smooth periodic extension. Leibniz's rule gives
\begin{equation}\label{eq:truncated-bounds}
 \sup_{y\in\R,\ R\ge1}\|f_R^y\|_{\Cb M}\le C_{M,\beta}\|f\|_{\Cb M}.
\end{equation}
Adjacent truncations $f_R^y,f_{2R}^y$ agree on $[-R,R]$ and have periods $8R,16R$. By \autoref{prop:period-comparison}, for fixed $T$, every integer $m\ge0$, and $p_*>0$,
\begin{equation}\label{eq:truncated-convergence}
 \sup_{y\in\R,\ |t|\le T}\|u_R^y(t)-u_{2R}^y(t)\|_{C^m([-1,1])}\le CR^{-p_*},
\end{equation}
where $C$ depends only on finitely many initial seminorms. For the quantitative estimate under \eqref{eq:scale-condition}, the right side is $C(1+T)R^{-p_*}$ with $C$ independent of $T$.

\subsection{Identification of the centered limits}
For a dyadic $R=2^l$, set
\[
 F_{m,R}(t,y)=\partial_x^mu_R^y(t,0).
\]
By \eqref{eq:truncated-convergence} and geometric summation there is a uniform limit $F_m$ on $[-T,T]\times\R$ with
\begin{equation}\label{eq:limit-rate}
 \sup_{y,\ |t|\le T}|F_m(t,y)-F_{m,R}(t,y)|\le CR^{-p_*}.
\end{equation}
The limits agree for different $T$. At the first scale $R=1$, the crude energy-class bounds are uniform in $y$, so $F_m$ is bounded on every finite time strip. Put $u(t,y)=F_0(t,y)$.

We identify $F_m$ with the spatial derivatives of $u$. Put $u_R(t,x):=u_R^0(t,x)$. Fix a compact interval $[-L,L]$ and take $R\ge2L+2$. For $|y|\le L$, the initial data of $u_R(t,y+x)$ and $u_R^y(t,x)$ coincide on $[-R/2,R/2]$. Both periods equal $8R=16(R/2)$. Applying \autoref{prop:period-comparison} at scale $R/2$ gives
\[
 \sup_{|t|\le T,\ |y|\le L}
 |\partial_x^mu_R(t,y)-F_{m,R}(t,y)|\le CR^{-p_*}.
\]
Consequently $\partial_x^mu_R\to F_m$ uniformly on every compact time-space rectangle along dyadic $R$. Uniform convergence of successive derivatives proves $F_m=\partial_x^mu$, so
\begin{equation}\label{eq:local-convergence}
 u_R\longrightarrow u\quad\text{in }C([-T,T];C_{\rm loc}^m(\R))
 \qquad\text{for every }m.
\end{equation}
Moreover, \eqref{eq:limit-rate} is an approximation estimate for the actual spatial derivatives. The same proof with any starting scale followed by its dyadic multiples yields the same limit by uniqueness below.

Passing to the limit in the integral equation for $u_R$, using \eqref{eq:local-convergence} at order at least three, gives
\[
 u(t,x)=f(x)+\int_0^t[-u_{xxx}+6uu_x](v,x)\,dv.
\]
In particular, the equation holds classically. The uniform bounds on all spatial derivatives also give, for each $m$,
\[
 \|u(t)-u(s)\|_{\Cb m}\le C_{m,T}|t-s|,
\]
by differentiating the integral equation in space. Since the right side of the PDE is a continuous polynomial differential map $\Cb{m+3}\to\Cb m$, it is continuous in time with values in $\Cb m$. Repeated time differentiation proves $u\in C^\infty(\R_t;\Cb\infty(\R_x))$.

The boundedness on each time strip and strong continuity in $\Cb0$ make $u$ a bounded distributional solution with weak-* continuous time representative in the sense of \cite[Definition~1.1]{CKV}. By \cite[Theorem~1.2]{CKV}, it is unique on each open finite time interval. Autonomy and uniqueness give the group property; translation invariance gives
\[
 \Phi^t(T_yf)=T_y\Phi^tf,\qquad T_yf(x)=f(x+y).
\]
If $f$ was periodic, its classical periodic solution is also a bounded solution on the line and therefore coincides with the one just constructed.

\subsection{Polynomial time growth}
Fix $m\ge0$ and $\varepsilon>0$. Choose $a\in(1/3,1/2)$ so close to $1/3$ that
\begin{equation}\label{eq:time-exponent}
 \frac{m+2}{3(1-2a)}\le m+2+\varepsilon.
\end{equation}
Choose $p_*\ge1$, then $N,M$ as in \autoref{prop:period-comparison} for this $m,p_*,a$. For $T\ge0$, let $R_0$ be the smallest dyadic number at least $C_0(1+T)^{1/(1-2a)}$, with $C_0\ge1$ as in \eqref{eq:scale-condition}. Using the quantitative version of \eqref{eq:truncated-convergence} starting at $R_0$ and the crude bounds at $R_0$,
\[
 \sup_{|t|\le T}\|\partial_x^mu(t)\|_\infty
 \le CR_0^{(m+2)/3}+C(1+T)\sum_{j\ge0}(2^jR_0)^{-p_*}
 \le C(1+T)^{(m+2)/(3(1-2a))}.
\]
Here the series term is uniformly bounded since $p_*\ge1$ and $R_0\gtrsim(1+T)^{1/(1-2a)}$. The same estimate holds for derivatives of lower order. Taking $T=|t|$ and using \eqref{eq:time-exponent} proves \eqref{eq:growth}. The exponent is not claimed to be endpoint sharp.

\section{Stability, locality, and almost periodicity}\label{sec:stability-locality-ap}

\subsection{Stability for the physical flow}
We prove \eqref{eq:stability}. Take $f,g$ in the specified smooth bounded class and truncate both at the same center and dyadic scale $R$. Write
\[
 u=u_R^{y,f},\qquad v=u_R^{y,g},\qquad w=u-v.
\]
Their difference satisfies, on the common period $8R$,
\[
 w_t=-w_{xxx}+3\partial_x[(u+v)w].
\]
For integer $k\ge0$, use the derivative-sum $H^k$ norm on this period. The linear dispersive term is skew-adjoint. In the highest transport term integrate $(u+v)\partial_x^{k+1}w$ by parts, and bound all other terms by Leibniz's rule. This yields
\begin{equation}\label{eq:linear-energy}
 \left|\frac{d}{dt}\|w\|_{H^k(0,8R)}^2\right|
 \le C_k\|u+v\|_{\Cb{k+1}}\|w\|_{H^k(0,8R)}^2.
\end{equation}
The constants do not depend on the period. Since periodic evolutions agree with full-line evolutions of their periodic data, the already-proved a priori estimate at order $m+2$ in \eqref{eq:growth} controls the coefficient for $k=m+1$ uniformly in $y,R$. Increase the number $M$ of bounded initial seminorms to accommodate this estimate and \eqref{eq:limit-rate}. Gronwall in both directions gives
\[
 \sup_{|t|\le T}\|w\|_{H^{m+1}(0,8R)}
 \le C_{m,B,T}\|w(0)\|_{H^{m+1}(0,8R)}
 \le CR^{1/2}\|f-g\|_{\Cb{m+1}}.
\]
The last inequality follows from the cutoff support and Leibniz's rule. The uniform embedding $H^{m+1}(0,8R)\hookrightarrow\Cb m$ follows from \eqref{eq:one-d-sobolev} and $8R\ge1$. With \eqref{eq:limit-rate}, this proves
\begin{equation}\label{eq:stability-approx}
 \sup_{|t|\le T}\|\Phi^tf-\Phi^tg\|_{\Cb m}
 \le C_{m,p_*,B,T}\bigl(R^{-p_*}+R^{1/2}\|f-g\|_{\Cb{m+1}}\bigr).
\end{equation}
For $0<d=\|f-g\|_{\Cb{m+1}}\le1$, choose a dyadic $R$ comparable to $d^{-1/(p_*+1/2)}$. This yields the exponent $p_*/(p_*+1/2)$. Taking $p_*=\alpha/[2(1-\alpha)]$ proves \eqref{eq:stability}. The case $d=0$ follows by uniqueness, and $d>1$ by the uniform a priori bound. This proves continuity and bounded-set control in the Fr\'echet topology. Joint continuity of the group follows from uniform-in-time continuity and time continuity of each solution, completing \autoref{thm:physical}.

\subsection{Locality and the local topology}
If $f=g$ on $[y-R,y+R]$ and $R\ge2$, choose dyadic $r$ with $R/4<r\le R/2$. Then $f_r^y=g_r^y$, since the cutoff is supported in $[-2r,2r]$. Comparing their full-line evolutions with the same periodic truncation via \eqref{eq:limit-rate} proves \eqref{eq:locality}. For $1\le R<2$ use the a priori bounds.

For local continuity, the same proof as \eqref{eq:stability-approx}, at a single center $y$, gives the stronger estimate
\begin{equation}\label{eq:localized-stability}
 \sup_{|t|\le T}|\partial_x^m(\Phi^tf-\Phi^tg)(y)|
 \le C\bigl(R^{-p_*}+R^{1/2}\|f-g\|_{\Cb{m+1}([y-2R,y+2R])}\bigr)
\end{equation}
for dyadic $R\ge1$. If $f_n\to f$ in $C_{\rm loc}^\infty$ and all data lie in a common bounded $\Cb\infty$ set, take $R$ large and then $n$ large, uniformly for $y$ in any fixed compact interval. This proves the local continuity claim of \autoref{thm:stability}.

\subsection{Spatial hulls}
For Bohr almost periodic $f\in\Cb\infty$, its translation family is relatively compact in $\Cb0$ by the Bochner criterion and has uniform bounds at every derivative order. Global interpolation on translates of nested unit intervals, with uniform constants, shows that any sequence of translates converging in $\Cb0$ is Cauchy in every $\Cb m$. Hence the translation hull $H(f)$ is compact in $\Cb\infty$ and equals the ordinary uniform hull as a set and topological space. The continuous bijection $\Phi^t$, with inverse $\Phi^{-t}$, is equivariant under spatial translation and maps $H(f)$ homeomorphically onto $H(\Phi^tf)$. This proves Bohr almost periodicity of $\Phi^tf$.

For a Bohr almost periodic function, the additive group of its Fourier--Bohr frequencies is the character group of its compact translation hull, identified as spatial characters by the dense homomorphism from $\R$. The equivariant hull homeomorphism preserves this group. Equivalently, continuous observables on a hull are uniformly approximated by finite products of its characters, giving one inclusion of frequency groups; the inverse homeomorphism gives the other.

For the limit-periodic assertion, the same conclusion follows directly. Take periodic $p_n\to f$ uniformly. Smooth them by a common compactly supported mollifier of width $\delta$. For fixed $\delta$, the smoothed data converge to the smoothed $f$ in every $\Cb m$. As $\delta\downarrow0$, the smoothed $f$ converges in the same Fr\'echet topology, since every derivative of $f$ is uniformly continuous by boundedness of the next derivative. A diagonal choice produces smooth periodic data converging to $f$ in $\Cb\infty$. Their images remain periodic and converge to $\Phi^tf$ by uniform continuity of the flow on the convergent sequence, proving limit-periodicity. This proves \autoref{cor:ap}. The smoothness hypothesis distinguishes the result from the counterexample in \cite{CKV}.

\section{Finite-regularity classical existence}\label{sec:finite-regularity}

The fixed-order estimate in \autoref{rem:fixed-order} gives a version of the construction on bounded sets of smooth data with $\|f\|_{\Cb{72}}\le B$: the centered truncation error in every derivative up to order three is at most $C_{B,T}R^{-2/3}$ by dyadic summation. The corresponding $\Cb3$ bound is independent of higher initial norms. The argument of Section~\ref{sec:construction} up to order three yields a classical solution; for smooth data it is the one already constructed.

For smooth $f,g$ on this bounded set, repeat the decomposition leading to \eqref{eq:stability-approx} at $m=3$, but keep the scale $R$ fixed. We do not need a period-independent $\Cb5$ bound: the crude estimates of \autoref{lem:energy} bound the $\Cb5$ norms of the two periodic truncations by $C_B(8R)^{7/3}$. Equation \eqref{eq:linear-energy} at $k=4$ therefore gives a finite constant $C_{B,T,R}$ independent of the centers and higher initial norms. Uniform embedding and the truncation errors give
\begin{equation}\label{eq:finite-stability}
 \sup_{|t|\le T}\|\Phi^tf-\Phi^tg\|_{\Cb3}
 \le C_{B,T}R^{-2/3}+C_{B,T,R}\|f-g\|_{\Cb4}.
\end{equation}
This proves uniform continuity with the stated input and output topologies on the indicated bounded class.

For real $f\in W^{72,\infty}$, let $f_\delta=\rho_\delta*f$ be ordinary smooth mollifications. The initial $\Cb{72}$ norms are bounded uniformly by the $W^{72,\infty}$ norm, and $f_\delta\to f$ in $\Cb4$, since the weak derivatives through order four have bounded Lipschitz representatives. The corresponding smooth solutions form a Cauchy family in $C([-T,T];\Cb3)$ by \eqref{eq:finite-stability}, first choosing $R$ large and then taking the mollification parameters small. Their limit satisfies the integral equation in $\Cb0$, whose right side is continuous in time; hence it lies in $C^1([-T,T];\Cb0)$. Limits for different $T$ agree, and \cite[Theorem~1.2]{CKV} gives uniqueness. Taking limits in \eqref{eq:finite-stability} proves stability on bounded $W^{72,\infty}$ sets. This proves \autoref{thm:finite}. We do not assert that the solution remains in $W^{72,\infty}$ or that a group has been constructed on that finite-regularity data space.

\section{Application to quasi-periodic phase spaces}\label{sec:phase}

Although the physical flow preserves smooth spatial almost periodicity, it does not by itself control all phase derivatives of quasi-periodic solutions: the physical derivative has Fourier multiplier $i\omega\cdot n$, which may be arbitrarily small even for large $|n|$. We recover transverse derivatives without dividing by this multiplier.

\subsection{Uniform phase Lipschitz estimate}
Assume $|\omega|\le b_0$ and $\|v_0\|_{C^{80}(\T^\nu)}\le B_0$. Initially take $v_0$ smooth and $\omega$ with a common physical period, in particular $\omega\in\mathbb Q^\nu$. For each $\theta\in\T^\nu$, the periodic KdV equation with datum $x\mapsto v_0(\theta+\omega x)$ gives a smooth phase family $v(t,\theta)$ by evaluation at $x=0$. Translation covariance gives the orbit identity and \eqref{eq:phase}. The case $\omega=0$ gives the stationary phase solution.

Here and for the cutoff families below we use smooth dependence on smooth finite-dimensional families at fixed period. For mean-zero data this follows from the analytic implicit function theorem applied to the local periodic contraction in \cite[Section~7.5]{CKSTT}, at arbitrarily high Sobolev orders, and iteration along the smooth periodic solution. For data of mean $m_0$, the formula $u(t,x)=m_0+w(t,x+6m_0t)$ reduces to the mean-zero solution $w$ and preserves smooth dependence of smooth families. No uniform parameter-dependence bound in the period is needed.

For arbitrary $R\ge1$, let $U_R(t,\theta,x)$ be the periodic KdV solution on period $8R$ with datum
\[
 U_R(0,\theta,x)=\beta(x/R)v_0(\theta+\omega x),
 \qquad x\in[-4R,4R].
\]
The initial physical $\Cb{72}$ bounds are uniform in $R,\theta,\omega$. The fixed-order estimate of Section~\ref{sec:finite-regularity}, applied to these smooth periodic data, implies
\begin{equation}\label{eq:phase-c3}
 \sup_{R,\theta,\ |t|\le T}\|U_R(t,\theta,\cdot)\|_{\Cb3}\le C_T.
\end{equation}
Here and below $C_T$ may depend on $B_0,b_0,\nu,T$, but not on physical periods, and $C_t$ in a norm denotes $C([-T,T];\cdot)$. Put
\[
 W_i=\partial_{\theta_i}U_R,\qquad Z_{i\ell}=\partial_{\theta_i}\partial_{\theta_\ell}U_R.
\]
Differentiation gives
\begin{align*}
 (W_i)_t&=-(W_i)_{xxx}+6\partial_x(U_RW_i),\\
 (Z_{i\ell})_t&=-(Z_{i\ell})_{xxx}+6\partial_x(U_RZ_{i\ell})+6\partial_x(W_iW_\ell).
\end{align*}
Using the energy calculation \eqref{eq:linear-energy} with the inhomogeneous term, at order two for $W_i$ and order one for $Z_{i\ell}$, together with \eqref{eq:phase-c3}, gives
\begin{equation}\label{eq:phase-differentiated}
 \sup_{\theta,\ |t|\le T}\|W_i\|_{H_x^2(0,8R)}\le C_TR^{1/2},
 \qquad
 \sup_{\theta,\ |t|\le T}\|Z_{i\ell}\|_{H_x^1(0,8R)}\le C_TR.
\end{equation}
Their initial Sobolev norms are $O(R^{1/2})$ by the support and mixed derivative bounds of the cutoff data. For the second equation, the source has $H_x^1$ norm at most $C\|W_i\|_{H_x^2}\|W_\ell\|_{H_x^2}\le C_TR$, by \eqref{eq:one-d-sobolev} and Leibniz's rule. Gronwall then yields \eqref{eq:phase-differentiated} in both time directions.

Put $v_R(t,\theta)=U_R(t,\theta,0)$. Evaluation and \eqref{eq:phase-differentiated} imply
\[
 \|\nabla_\theta^2v_R\|_\infty\le C_TR.
\]
The $C^0$ comparison in \autoref{rem:fixed-order} gives
\[
 \|v_R-v_{2R}\|_{C_tL^\infty}\le C_TR^{-4}.
\]
Interpolation along coordinate lines on the fixed phase torus gives
\[
 \|\nabla_\theta(v_R-v_{2R})\|_{C_tL^\infty}
 \le C\bigl(\|v_R-v_{2R}\|_{C_tL^\infty}
 +\|v_R-v_{2R}\|_{C_tL^\infty}^{1/2}
 \|\nabla_\theta^2(v_R-v_{2R})\|_{C_tL^\infty}^{1/2}\bigr)
 \le C_TR^{-3/2}.
\]
Thus the dyadic sequence converges in $C([-T,T];C^1(\T^\nu))$ with a uniform bound. Its limit at each $\theta$ is the physical evolution evaluated at $x=0$ by Section~\ref{sec:construction} for the smooth physical datum $v_0(\theta+\omega x)$. For periodic frequencies this is the classical phase family by uniqueness. Hence
\begin{equation}\label{eq:phase-lipschitz}
 \sup_{|t|\le T}\bigl(\|v(t)\|_\infty+\|\nabla_\theta v(t)\|_\infty\bigr)
 \le C_T,
\end{equation}
uniformly in the periodic frequencies with $|\omega|\le b_0$. This estimate is genuinely transverse: it is valid for every phase direction, including kernel directions at a resonant frequency.

\subsection{Sobolev energy and stability}
Fix integer $s>\nu/2+80$ and an initial $H^s$ bound $B_1$. By Sobolev embedding, the phase $C^{80}$ bound used above follows from $B_1$. For smooth phase solutions and integer $r\ge s$, standard Sobolev product and commutator estimates on the fixed torus give
\begin{equation}\label{eq:phase-energy}
 \left|\frac{d}{dt}\|v\|_{H^r}^2\right|
 \le C_{r,\nu}|\omega|\|\nabla_\theta v\|_\infty\|v\|_{H^r}^2.
\end{equation}
Indeed, $\partial_\omega^3$ is skew-adjoint and commutes with $\Lambda^r=(1-\Delta_\theta)^{r/2}$. In $\Lambda^r(v\partial_\omega v)$, the leading term $v\partial_\omega\Lambda^rv$ is integrated by parts. The commutator is bounded by $C\|\nabla v\|_\infty\|\partial_\omega v\|_{H^{r-1}}+C\|v\|_{H^r}\|\partial_\omega v\|_\infty$. By \eqref{eq:phase-lipschitz} and Gronwall, for periodic frequencies,
\begin{equation}\label{eq:phase-bounds}
 \|v\|_{C_tH^r}\le C_{r,\nu,s,b_0,B_1,T}\|v_0\|_{H^r}.
\end{equation}

Let $v,p$ solve at the same frequency, with both $C_tH^s$ norms bounded, and set $w=v-p$. Then
\[
 w_t=-\partial_\omega^3w+6v\partial_\omega w+6w\partial_\omega p.
\]
The energy calculation at order $s-1$ gives
\begin{equation}\label{eq:phase-diff-low}
 \|w\|_{C_tH^{s-1}}\le C_T\|w(0)\|_{H^{s-1}}.
\end{equation}
Here the transport commutator is controlled by $\|v\|_{H^s}$ because $s-1>\nu/2+1$, and the last product is bounded by $C|\omega|\|w\|_{H^{s-1}}\|p\|_{H^s}$. At order $s$, the tame product estimate for $w\partial_\omega p$ yields a bound by
\[
 C|\omega|\bigl(\|w\|_{H^s}\|\nabla p\|_\infty+\|w\|_\infty\|p\|_{H^{s+1}}\bigr).
\]
Using \eqref{eq:phase-diff-low} in the resulting norm inequality gives
\begin{equation}\label{eq:phase-diff}
 \|w\|_{C_tH^s}\le C_T\bigl(\|w(0)\|_{H^s}
 +\|p\|_{C_tH^{s+1}}\|w(0)\|_{H^{s-1}}\bigr).
\end{equation}
All constants are uniform when $|\omega|$, the indicated $H^s$ solution norms, and $T$ are bounded. These estimates also hold with $r\ge s$ replacing $s$ and with an added forcing term at the corresponding order, by the same calculation. Uniqueness at the stated finite regularity follows directly from the $L^2$ energy estimate for
\[
 w_t=-\partial_\omega^3w+3\partial_\omega[(v+p)w],
\]
with coefficient $3\|\partial_\omega(v+p)\|_\infty$ in the squared norm estimate.

\subsection{Frequency limits and finite regularity}
First fix a smooth real datum $f$. For two periodic frequencies $\omega,\omega'$, the difference equation written at frequency $\omega$ has extra forcing
\[
 F=-(\partial_\omega^3-\partial_{\omega'}^3)p+6p(\partial_\omega-\partial_{\omega'})p.
\]
The multiplier bound $|(\omega\cdot n)^3-(\omega'\cdot n)^3|\le3b_0^2|\omega-\omega'||n|^3$ and Sobolev algebra estimates imply
\[
 \|F\|_{H^r}\le C|\omega-\omega'|\bigl(\|p\|_{H^{r+3}}+\|p\|_{H^{r+1}}^2\bigr).
\]
The energy calculation at order $r$ and \eqref{eq:phase-bounds} for the smooth datum therefore give
\begin{equation}\label{eq:frequency-difference}
 \|\Phi_\omega(f)-\Phi_{\omega'}(f)\|_{C_tH^r}
 \le C_{f,r,b_0,T}|\omega-\omega'|,\qquad r\ge s.
\end{equation}
Passing from rational vectors to arbitrary real vectors using \eqref{eq:frequency-difference} constructs smooth solutions for every frequency. The limit is independent of the approximating sequence, agrees at all orders and times, and solves the integral equation in $H^{r-3}$ by continuity of multipliers and products. Equations \eqref{eq:phase-bounds}--\eqref{eq:frequency-difference} remain valid for smooth data at the limiting frequencies.

Let $P_N$ be projection onto $|n|\le N$, $N\ge1$. For smooth $f$ in a bounded $H^s$ set, the solutions with data $f$ and $P_Nf$ obey \eqref{eq:phase-diff}. In this estimate the latter solution satisfies
\[
 \|p\|_{C_tH^{s+1}}\le C_T N\|f\|_{H^s},
 \qquad
 \|(I-P_N)f\|_{H^{s-1}}\le N^{-1}\|(I-P_N)f\|_{H^s}.
\]
Consequently
\begin{equation}\label{eq:truncation-comparison}
 \|\Phi_\omega(f)-\Phi_\omega(P_Nf)\|_{C_tH^s}
 \le C_T\|(I-P_N)f\|_{H^s},
\end{equation}
uniformly in bounded frequencies. For general $f\in H^s$, applying \eqref{eq:truncation-comparison} to $P_{N'}f$, $N'\ge N$, shows that the smooth solutions are Cauchy in $C_tH^s$. Their strong limit satisfies \eqref{eq:phase} in $H^{s-3}$, giving time differentiability and global existence. The uniform bound \eqref{eq:phase-bounds} at $r=s$ and the smoothing estimate \eqref{eq:truncation-comparison} pass to the limit. Uniqueness gives the group property.

For joint continuity, suppose $(\omega_j,f_j)\to(\omega,f)$ in $\R^\nu\times H^s$. For fixed $N$, insert the three intermediate solutions with parameters $(\omega_j,P_Nf_j)$, $(\omega_j,P_Nf)$, and $(\omega,P_Nf)$. The first and last truncation errors are bounded by
\[
 C_T\bigl(\|(I-P_N)f_j\|_{H^s}+\|(I-P_N)f\|_{H^s}\bigr).
\]
At fixed $N$, the difference of the first two truncated solutions tends to zero by \eqref{eq:phase-diff}, and the difference involving the change of frequency tends to zero by \eqref{eq:frequency-difference}. Taking $j\to\infty$ and then $N\to\infty$ proves joint continuity and the bounded-set assertion of \autoref{thm:phase}.

Finally, for any real $\omega$ and $f\in H^s$, the high phase regularity implies that $v(t,\omega x)$ is a bounded classical physical solution on compact time intervals by the chain rule. Its initial profile belongs to $W^{72,\infty}(\R)$ (indeed to $\Cb{80}$). It agrees by uniqueness of \cite{CKV} with the physical solution of \autoref{thm:finite}. This completes the proof, including resonant frequencies and $\omega=0$.

\section*{Formalization and reproducibility}\label{sec:formalization}
The accompanying Lean 4 development is publicly available in the \href{\leanrepo}{formalization repository} \cite{wang2026formalization}. The reference revision is commit \href{\leanrepo/commit/\leancommit}{\texttt{e468dfd}}. The Lean declarations and clauses corresponding to \autoref{thm:physical}, \autoref{thm:stability}, \autoref{cor:ap}, \autoref{thm:finite} and \autoref{thm:phase} are listed in \href{\leanrepo/blob/\leancommit/THEOREMS.md}{\texttt{THEOREMS.md}}. The repository reports a successful \texttt{lake build} with Lean 4.35.0 and Mathlib v4.35.0, with no \texttt{sorry}/\texttt{admit} in the two main source files. The KdV target is \texttt{lake build KdVNondecaying}; the audit can be run with \texttt{python scripts/check\_axioms.py} after building the default targets.

The KdV development is not axiom-free. Its three project axioms assert global existence of smooth periodic KdV solutions at each fixed period, uniqueness of bounded weak solutions that agree at an interior time of a bounded interval, and joint smoothness in time, space and parameters of solutions to smooth finite-dimensional families of data at fixed period. The frequency-group clause in \autoref{cor:ap} also depends on the Pontryagin adapter axiom \texttt{PontryaginDual.eval\_injective}, which asserts that continuous characters separate points of compact abelian groups. The exact Lean statements and per-theorem \texttt{\#print axioms} output are recorded in \href{\leanrepo/blob/\leancommit/AXIOMS.md}{\texttt{AXIOMS.md}}.

\section*{Disclosure of AI assistance}

All mathematical derivations in this paper were produced mostly by ChatGPT (5.6sol, 6.0Astra, 6.1Astra, 6.2Astra). The human author's role was to provide guidance and direction: posing the problems, selecting strategies, pointing to relevant literature and intermediate targets, and evaluating the AI's output. The author has not yet completely digest all the technical details and rewritten them, which will be presented in a few days. The main results were additionally formalized in Lean~4 by ChatGPT (6.1Astra, 6.2Astra) and Deepseek v4.1.

\bibliographystyle{abbrv}
\bibliography{reference}

@article{CKV,
  author  = {Chapouto, Andreia and Killip, Rowan and Vi\c{s}an, Monica},
  title   = {Bounded solutions of {KdV}: uniqueness and the loss of almost periodicity},
  journal = {Duke Mathematical Journal},
  year    = {2024},
  volume  = {173},
  number  = {7},
  pages   = {1227--1267},
  eprint  = {2209.07501},
  archivePrefix = {arXiv},
  primaryClass  = {math.AP}
}

@article{DG,
  author  = {Damanik, David and Goldstein, Michael},
  title   = {On the existence and uniqueness of global solutions for the {KdV} equation with quasi-periodic initial data},
  journal = {Journal of the American Mathematical Society},
  year    = {2016},
  volume  = {29},
  pages   = {825--856},
  doi     = {10.1090/jams/837}
}

@article{KV,
  author  = {Killip, Rowan and Vi\c{s}an, Monica},
  title   = {{KdV} is well-posed in {$H^{-1}$}},
  journal = {Annals of Mathematics},
  year    = {2019},
  volume  = {190},
  number  = {1},
  pages   = {249--305},
  doi     = {10.4007/annals.2019.190.1.5}
}

@article{Menikoff,
  author  = {Menikoff, Alan},
  title   = {The existence of unbounded solutions of the {Korteweg--de Vries} equation},
  journal = {Communications on Pure and Applied Mathematics},
  year    = {1972},
  volume  = {25},
  pages   = {407--432}
}

@article{Rybkin,
  author  = {Rybkin, Alexei},
  title   = {{KdV} equation beyond standard assumptions on initial data},
  journal = {Physica D},
  year    = {2018},
  volume  = {365},
  pages   = {1--11},
  eprint  = {1710.02933},
  archivePrefix = {arXiv},
  primaryClass  = {math.AP}
}

@misc{wang2026formalization,
  author       = {Wang, Yubo},
  title        = {{KdV} and {Benjamin--Ono} with non-decaying initial data: {Lean 4} formalization},
  year         = {2026},
  howpublished = {GitHub repository},
  url          = {https://github.com/wybwyb1/Global-wellposedness-for-nonlinear-dispersive-equation-with-non-decaying-initial-data},
  note         = {Lean 4.35.0 / Mathlib v4.35.0}
}

@article{KdV1895,
  author  = {Korteweg, Diederik Johannes and de Vries, Gustav},
  title   = {On the change of form of long waves advancing in a rectangular canal, and on a new type of long stationary waves},
  journal = {Philosophical Magazine},
  series  = {5},
  volume  = {39},
  number  = {240},
  pages   = {422--443},
  year    = {1895},
  doi     = {10.1080/14786449508620739}
}

@article{ZK,
  author  = {Zabusky, Norman J. and Kruskal, Martin D.},
  title   = {Interaction of ``solitons'' in a collisionless plasma and the recurrence of initial states},
  journal = {Physical Review Letters},
  volume  = {15},
  pages   = {240--243},
  year    = {1965},
  doi     = {10.1103/PhysRevLett.15.240}
}

@article{GGKM,
  author  = {Gardner, Clifford S. and Greene, John M. and Kruskal, Martin D. and Miura, Robert M.},
  title   = {Method for solving the {Korteweg--de Vries} equation},
  journal = {Physical Review Letters},
  volume  = {19},
  pages   = {1095--1097},
  year    = {1967},
  doi     = {10.1103/PhysRevLett.19.1095}
}

@article{Lax,
  author  = {Lax, Peter D.},
  title   = {Integrals of nonlinear equations of evolution and solitary waves},
  journal = {Communications on Pure and Applied Mathematics},
  volume  = {21},
  pages   = {467--490},
  year    = {1968},
  doi     = {10.1002/cpa.3160210503}
}

@article{Bourgain,
  author  = {Bourgain, Jean},
  title   = {Fourier transform restriction phenomena for certain lattice subsets and applications to nonlinear evolution equations. {Part II}: The {KdV} equation},
  journal = {Geometric and Functional Analysis},
  volume  = {3},
  pages   = {209--262},
  year    = {1993},
  doi     = {10.1007/BF01895688}
}

@article{CKSTT,
  author  = {Colliander, James and Keel, Markus and Staffilani, Gigliola and Takaoka, Hideo and Tao, Terence},
  title   = {Sharp global well-posedness for {KdV} and modified {KdV} on {$\mathbb R$} and {$\mathbb T$}},
  journal = {Journal of the American Mathematical Society},
  volume  = {16},
  number  = {3},
  pages   = {705--749},
  year    = {2003},
  doi     = {10.1090/S0894-0347-03-00421-1}
}

\end{document}